\documentclass[11pt,a4paper]{article}
\usepackage[margin=26mm,top=24mm,bottom=25mm,headheight=14pt]{geometry}
\usepackage[T1]{fontenc}
\usepackage{lmodern,amsmath,amssymb,amsthm,microtype,enumitem,fancyhdr}
\usepackage{xcolor,hyperref}
\definecolor{ink}{RGB}{14,71,91}
\hypersetup{colorlinks=true,linkcolor=ink,citecolor=ink,urlcolor=ink,
pdfauthor={Pascal Ochem},
pdftitle={Undecidability of binary avoidability for triples of distinct variables}}
\newtheorem{theorem}{Theorem}
\newtheorem{lemma}[theorem]{Lemma}
\newtheorem{corollary}[theorem]{Corollary}

\newcommand{\eps}{\varepsilon}
\newcommand{\Z}{\mathbb Z}
\newcommand{\Fac}{\operatorname{Fac}}
\newcommand{\CC}{\mathcal C}
\newcommand{\M}{\mathcal M}
\setlist{itemsep=2pt,topsep=5pt,leftmargin=1.8em}
\title{\LARGE\bfseries Undecidability of binary avoidability\\[2pt]
for triples of distinct variables}
\author{Pascal Ochem\thanks{This work is supported by the ANR project
CADO (ANR-24-CE48-3758-01).}\\[3pt]
\small LIRMM, Universit\'e de Montpellier, CNRS, Montpellier, France\\[-2pt]
\small\texttt{ochem@lirmm.fr}}
\date{}
\begin{document}
\maketitle

\begin{abstract}
We prove that deciding whether a formula is $2$-avoidable is
$\Pi^0_1$-complete, even when every fragment consists of three
distinct variables. Given a deterministic two-counter machine, we
construct a formula of index two if the machine runs forever and
of index three if it halts. The ternary Thue--Morse word avoids
all the resulting formulas. A fixed subformula of fifteen triples
suffices to prove this upper bound.

For a one-instruction loop the construction yields a $2$-avoidable
formula with no morphic binary avoider. Joining its fragments gives
a single pattern with the same property, disproving Cassaigne's
conjecture. The proof uses a quadratic lower bound on the distance
between repeated factors of recurrent binary avoiders. We formalize
the reduction, the index dichotomy and both counterexamples in Lean.
\end{abstract}

\section{Statement and plan}

A formula $F$ is a finite nonempty set of nonempty words on variables,
called fragments. A match in a word $w$ is a single nonerasing
substitution of words for variables making every fragment a factor of
$w$. The factors may overlap and their order is free. The least alphabet
size admitting an infinite word without a match is $\lambda(F)$, with
value $\infty$ when no such alphabet exists. We use one-sided infinite
words unless stated otherwise. A pattern is a formula with one
fragment. McNulty~\cite[p.~3, Problem~0]{McN} and
Ochem~\cite[p.~9, Question~1]{HDR} ask whether the avoidability
index of a pattern is computable. Our reduction answers this
question even when the only possible indices are two and three.

\begin{theorem}\label{results}
Deciding $2$-avoidability is $\Pi^0_1$-complete under computable
many-one reductions even when \textbf{every fragment consists of
three distinct variables}.
Given a deterministic two-counter machine $T$ started at zero, one can
effectively construct such a formula $G_T$ with
\[
  \lambda(G_T)=
  \begin{cases}
     2 &\text{if $T$ runs forever},\\
     3 &\text{if $T$ halts}.
  \end{cases}
\]
Every variable occurs in at least two distinct fragments of $G_T$.
All the $G_T$ contain the same $15$-fragment formula of index three
up to renaming. The ternary Thue--Morse word avoids them all.
\end{theorem}

The length bound is sharp. Every infinite binary word has a square
$uu$, since it either has equal consecutive bits or alternates.
Sending every variable to $u$ realizes every formula with fragments
of length at most two.

The set of finite indices is unbounded even for triples of
distinct variables in which each variable occurs at most four
times overall~\cite{indices}. Here we allow arbitrary multiplicity.
The obstruction to computing the index already occurs at the
smallest possible pair of finite indices.

\paragraph{Morphic witnesses.}
Cassaigne conjectured that every avoidable pattern of index $k$
has a morphic avoider on $k$ letters~\cite[p.~10, Conjecture~5]{HDR}.
In Section~\ref{morphic} we join fragments with fresh variables
to obtain a single pattern with the same index. The example
associated with a one-instruction loop disproves the conjecture
for $k=2$. This part of the argument is independent of the
undecidability of the source problem.

\paragraph{Road map.}
Sections~\ref{start}--\ref{reverse} obtain the simulation with
constants. Sections~\ref{alphabet}--\ref{compile} give an ordinary
formula $F_T$ on variables, with a binary encoding of a computation
as the intended avoider. Only cube-free binary words need to be
decoded, since a cube realizes every formula consisting of triples.
Section~\ref{three} transforms the entire formula into
triples of distinct variables. The ternary bound follows locally
from one doubled variable in the indexing word.
Section~\ref{conclude} completes the proof. The appendices describe
the finite checks and the scope
of the accompanying Lean proofs. The output sizes are computable
from the machine but make full enumeration impractical.

\section{The intermediate problem}\label{start}

A \emph{formula with constants} is a finite list of fragments, each
a nonempty word on variables and the fixed alphabet $\Sigma$.
It occurs in $x$ if we can replace every variable consistently by
a nonempty word on $\Sigma$, leaving the constants unchanged, so
that all the resulting fragments are factors of $x$. Distinct
witnesses may overlap. We allow a fragment consisting entirely of
constants, which simply tests for a particular factor.

\begin{theorem}\label{main}
From any deterministic two-counter machine starting with both
counters zero, we can effectively construct a finite alphabet
$\Sigma$ and a finite family $\M$ of formulas with constants on it
such that the following are equivalent.
\begin{enumerate}
\item The machine runs forever.
\item An infinite square-free word over $\Sigma$ avoids $\M$.
\item An infinite word over $\Sigma$ avoids $\M$.
\end{enumerate}
Each formula has at most four fragments. Its variables are flanked
by constants and occur once in each fragment.
\end{theorem}

We use machines with an increment, a test branching on zero with
decrement in the positive case, an unconditional transition with
no counter change, and a halting state with no exit. The undecidability of halting for two-counter machines~\cite{CM} gives
undecidability for this variant of simultaneous avoidance. For the
reverse implication we may pass to a two-sided avoiding word.
Use the tree whose nodes at depth $j+1$ are the length-$2j+1$
factors of the given word, with the two end letters deleted
to obtain a parent for $j>0$, and add a common root. This tree has
arbitrarily large depth and is finitely branching. An infinite
branch defines a word on $\Z$ all of whose factors occur in the
original word. A formula match there would give a match in the
original word using the same substitution.

Let $\CC=\Z/4\Z$, and for $p\in\{2,3\}$ let $\nu_p(i)$ denote the
largest $t$ with $p^t\mid i$ for a nonzero integer $i$. The word
used in the forward implication is indexed by positive integers.
Its first three coordinates are
\[
           R(i)=(\nu_2(i)\bmod4,\ \nu_3(i)\bmod4,\ i\bmod5).
\]
There is also a label from a finite alphabet $\Lambda$ specified
below. Write $\Sigma=\CC^2\times(\Z/5\Z)\times\Lambda$ and let
$\pi_p$ project to the coordinate for $p$. Whatever the labels,
a word with these first three coordinates is square-free. A square
of period $d$ would require $5\mid d$, so with $u=\nu_2(d)$
we have $d\ge 5\cdot2^u$. The first half contains an index of
valuation $u+1$, since these indices have gaps $4\cdot2^u$.
The corresponding index in the second half has valuation $u$.

\section{Comparing windows}\label{windows}

Use four equal-length windows $A,C,D,B$, possibly overlapping
or even coincident. Their \emph{discrepancy list} records, in order,
the columns at which the four letters are not all identical.
To forbid a nonempty list of $r$ such columns $(a_i,c_i,d_i,b_i)$,
start with the four fragments
\[
 \begin{array}{l}
 a_1 X_1 a_2 X_2 \cdots X_{r-1}a_r\\
 c_1 X_1 c_2 X_2 \cdots X_{r-1}c_r\\
 d_1 X_1 d_2 X_2 \cdots X_{r-1}d_r\\
 b_1 X_1 b_2 X_2 \cdots X_{r-1}b_r .
 \end{array}
\]
The $X_i$ are distinct. Include every variant obtained by omitting
the same subset of variables from all fragments, allowing empty gaps.
In one direction the intervening factors are identical, so no
discrepancy is missed. In the other direction discard the common
beginning and end of the windows. The remaining common intervening
pieces give the variable images.

For a fixed $p$ and a color $\gamma\in\CC$, extract from a pair
of windows $A,B$ the word of colors
\[
     \pi_p(a_i)\quad\text{for all }i\text{ with }
            \pi_p(b_i)=\gamma\ne\pi_p(a_i),
\]
in their original order. Keep the corresponding labels of $A$
available for further tests. Every comparison of two
windows is visible in the four-window list. Any selection which
rejects constant columns yields exactly the same ordered sequence
before and after the deletion of those columns.

\begin{lemma}\label{read}
Compare two factors of $R$ at distinct starts, and put $t$ equal to
the $p$-adic valuation of the distance between the starts. If the
extracted word contains at least two distinct colors, then
$\gamma=t\bmod4$. In this case the word consists exactly of the
$p$-colors at positions of the first window divisible by $p^{t+1}$,
with all occurrences of $\gamma$ deleted.
\end{lemma}
\begin{proof}
At aligned positions $i,j$ we have $\nu_p(i-j)=t$ (using absolute
values). If $\nu_p(i)<t$ then $\nu_p(j)=\nu_p(i)$. Otherwise both
valuations are at least $t$, and at least one is exactly $t$.
Thus every discrepancy in the projected colors has $t\bmod4$ on
one side. If $\gamma\ne t\bmod4$, the extracted word has at most one
color. If $\gamma=t\bmod4$, precisely the stated positions contribute.
\end{proof}

\section{Reading a complete grid}\label{grid}

The extraction of Lemma~\ref{read} loses the positions at which
the first color is $\gamma$. A second comparison recovers them.
Use three windows $A,C,D$. For a choice of $p$ and $\gamma$ let
\[
 X=\{i:\pi_p(C_i)=\gamma\ne\pi_p(A_i)\},\qquad
 Y=\{i:\pi_p(D_i)=\gamma+1\ne\pi_p(A_i)\}.
\]
Here $i$ denotes an offset. Retain the union $X\cup Y$ in order.
Accept if two entries $i<j$ of $X\cap Y$ satisfy
\[
 \pi_p(A_i)=\gamma+2,\qquad \pi_p(A_j)=\gamma+3,
\]
and no retained entry strictly between them has first color
$\gamma+2$. Equivalently, on seeing $\gamma+3$ in the intersection,
inspect the last retained $\gamma+2$ and check that it too belongs
to the intersection. This one scan is the same for both primes.

\begin{lemma}[Two comparisons]\label{gridlemma}
In an accepted comparison in the intended ruler, the start
differences from $A$ to $C,D$ have valuations $t,t+1$ at $p$,
respectively, where $t\equiv\gamma\pmod4$. The union $X\cup Y$
consists of \emph{all} positions of $A$ divisible by $p^{t+1}$.
\end{lemma}
\begin{proof}
Both shifts are nonzero. The two entries supply two different
first colors for each comparison. By Lemma~\ref{read} the
valuations $t,u$ of the shifts satisfy $t\equiv\gamma$ and
$u\equiv\gamma+1$ modulo four. Let $I<J$ be the two positions
in the first window, in absolute coordinates.

If $u\ge t+3$, both $I,J$ are multiples of $p^{u+1}$.
The position $I+p^{t+2}$ lies strictly between them and has
exact level $t+2$. It belongs to $X$ and has color $\gamma+2$,
a contradiction. If $t\ge u+2$, use $I+p^{u+1}$ instead. It has
exact level $u+1$, belongs to $Y$ and has the same forbidden color.
The congruences now force $u=t+1$.

By Lemma~\ref{read}, $X$ retains the multiples of $p^{t+1}$
except those of color $\gamma$. Each omitted multiple is divisible
by $p^{t+2}$ and is kept by $Y$. Nothing else can be kept.
\end{proof}

\paragraph{Example.}
Take $A$ starting at $1$ in the ruler, $p=2$, and the translates
by $5$ and $10$. With $\gamma=0$, the first comparison keeps the
even indices except those with $2$-color zero. The second comparison
puts $16$ back. The two indices $4,8$ belong to both selections,
and only $6$ lies between them in the union. The normalized sequence
of colors in the union starts again with the original ruler.

\subsection*{One local phase test}

Say that the first $a$ levels of a sequence $y$ of $p$-colors
are fixed with phase $b$ if
\begin{equation}\label{phase}
 y_i=\nu_p(i-b)\bmod4\qquad\text{for }i\not\equiv b\pmod{p^a}.
\end{equation}
Only valuations below $a$ are specified. The representative of
$b$ modulo $p^a$ does not matter. Use the same definition on finite
intervals. A phase in local indices is translated into global
coordinates by adding the origin of the interval.

\begin{lemma}[Overlapping phases]\label{overlap}
Suppose every length-$k$ interval of a two-sided sequence admits
a phase fixing its first five levels, where $k\ge512$. Then its
first four levels are fixed globally. All the local phases agree
with the global one modulo $p^4$.
\end{lemma}
\begin{proof}
If phases $b,b'$ for the same or adjacent intervals disagree
modulo $p^4$, put $t=\nu_p(b-b')<4$. The overlap contains an
index $i$ of valuation $t+1$ relative to $b$, since these indices
have gaps at most $2p^{t+1}\le162$. Its valuation relative to
$b'$ is $t$. The prescribed colors disagree. Chaining overlaps
proves the assertion.
\end{proof}

For an accepted comparison read the first window on $X\cup Y$,
in order, subtracting $\gamma+1$ modulo four from the $p$-colors
and keeping the labels unchanged. Call this the \emph{grid}.
For the intended ruler its normalized colors are simply
$\nu_p(j)\bmod4$ on consecutive integers $j$, by
Lemma~\ref{gridlemma}. For $p=2$ its levels $2$ and $3$ come
from original levels $t+3$ and $t+4$. The phase identifies these levels exactly, even when
higher levels have the same colors.

\section{A computation by periodic rows}\label{densities}

Replace each machine step by two idle transitions followed by
the original transition, using a clock modulo three. This changes
neither halting nor nonhalting. A transition includes its source,
destination, changes to both counters, and any zero-test requirement.
For a positive branch the tested counter is decremented. A zero
branch requires a zero value and leaves it unchanged.

Use one special blank label and all labels of the form
\[
                  (e,a_1,a_2,k_1,k_2).
\]
Here $e$ is an outgoing transition of the slowed machine,
$a_i\in\{0,1\}$ are digits, and $k_i\in[-5,2]\cap\Z$ are carries.
This is the promised finite alphabet $\Lambda$. A row is a
two-sided sequence of nonblank labels with common transition.
The first row, numbered $2$, has the first idle transition, digits
$1,1$ and carries $0,0$ throughout. Higher row numbers represent
later times.

Each entry in the next row is a parent with two consecutive children
in the current row. The children of consecutive parents partition
the current row in order. The transition at the parent must start
at the destination of the children's transition. For each counter
separately, let $a,a'$ be the two child digits, $b$ the parent
digit, and $k,k'$ the carries of this parent and the next parent
to its right. Impose
\begin{equation}\label{carry}
           k'-k=A b-B(a+a'),\qquad
           (A,B)=
           \begin{cases}
           (6,1)&\text{increment},\\
           (2,3)&\text{decrement},\\
           (2,1)&\text{no change}.
           \end{cases}
\end{equation}
The action is that of the child row. A zero branch additionally
requires $a=a'=1$ for the tested counter.

\begin{lemma}\label{run}
Suppose rows $2,\ldots,R$ satisfy the rules between successive
rows, have the prescribed initial row, and have a common positive
period $m$ in the row index, including the carries. Then the first
$R-2$ transitions form a valid computation from zero.
Conversely, if the machine runs forever, infinite rows exist
with children $2h,2h+1$ for parent $h$, $h\in\Z$. The labels
in row $r$ can be chosen periodic in their row index with a
period $D_r$ that is a power of three and satisfies
\[
                    D_r=1\quad\text{or}\quad D_r\le 2^r/5.
\]
\end{lemma}
\begin{proof}
Fix one counter. Write $N_r$ for the number of its ones in any
$m$ consecutive positions of row $r$. The count is independent of
the starting position since moving the interval by one removes and
inserts equal bits. Sum \eqref{carry} over $m$ consecutive parents
in row $r+1$. The carries telescope to zero by periodicity. The
children form $2m$ consecutive positions of row $r$, so
\begin{equation}\label{periodcount}
                        A N_{r+1}=2B N_r.
\end{equation}
For a counter value $v$ at row $r$, the induction invariant is
$3^v N_r=m$. Initially $N_2=m$ and $v=0$. On an increment
\eqref{periodcount} gives $3N_{r+1}=N_r$, and on a decrement
it gives $N_{r+1}=3N_r$. A decrement from zero would then give
$N_{r+1}=3m>m$. A zero branch requires every child bit to be
one, hence $N_r=m$ and $v=0$. For an unchanged counter the
count is unchanged. This proves legality and the invariant for
both counters by induction. The successor states agree by the
transition rule.

For the converse use the actual transitions. For a track with
value $v$ set $q=3^v$ and give position $h$ the bit
$\lfloor(h+1)/q\rfloor-\lfloor h/q\rfloor$. For a parent with
denominator $q'$ and child denominator $q$ we have $Aq=2Bq'$.
Use the carry
\[
            k(h)=A\lfloor h/q'\rfloor-B\lfloor 2h/q\rfloor.
\]
Taking the difference proves \eqref{carry}. With $a=A/2$
we have $aq=Bq'$ and hence, for every integer $h$,
\[
 q'k(h)=a\big((2h\bmod q)-2(h\bmod q')\big).
\]
Thus $-A<k(h)<B$, giving the common range $[-5,2]$.
In row $r$ at most $V=\lfloor(r-2)/3\rfloor$ machine steps
have been executed. All denominators of that row and its
predecessor divide $D_r=3^V$. The remainders show directly
that $D_r$ is a period of both carries as well as both digit tracks.
For $V=0$ it is one. For $V\ge1$ we have
$5\cdot3^V\le 2^{3V+2}\le 2^r$, starting with $15\le32$.
The initial carries are zero.
\end{proof}

\section{The forbidden family}\label{rules}

Put $K_p=64p^3$. Use the following finite tests.
\begin{enumerate}[label=\textup{(\arabic*)}]
\item\label{local}
Forbid every length-$512$ word of constants failing the following
requirements. The third coordinate increases by one modulo five.
For each prime the first five levels admit a phase. For $p=2$
the phase also gives blank labels at levels $0,1$ and the specified
initial row labels at level $2$. At level $3$ require the second
idle transition, digits $1,1$ and carries $0,0$.

\item\label{shape}
Use nonempty discrepancy lists of $A,C,D,B$ with at most
$37\,952$ columns. Apply the remaining rules only if $A,B$
differ at most $64$ times in each projected color separately.
For every $p,\gamma$ giving an accepted comparison on $A,C,D$
with grid length exactly $K_p$, require a phase fixing the
first five levels of the normalized grid.

\item\label{row}
For $p=2$ use that phase to read grid levels $2,3$.
Call their entries children and parents, respectively.
All these labels must be nonblank and the children must have a
common transition. Whenever a parent, both children at offsets
$-4,+4$ from it and the next parent at offset $16$ lie in the
grid, check the transition, zero test and two carry equations of
Section~\ref{densities}.

\item\label{equal}
With the same phase, require the labels of $A$ and $B$ to
agree at every child position.
\end{enumerate}
Forbid precisely the lists failing an applicable requirement.
Phases can be tried modulo $p^5$. Any two successful phases
agree modulo $p^4$ by the overlap argument, so the child and
parent positions are unambiguous. The fourth label is visible
at every retained position, since $A$ differs from $C$ or $D$ there.
Taking $B=A$ recovers the first three windows alone. It adds
no discrepancy and satisfies the two bounds of $64$ automatically.

\section{Constructing an avoider from a computation}\label{positive}

Suppose the machine runs forever. Use the first three coordinates
$R(i)$ and the rows supplied by Lemma~\ref{run}. At $i=2^r(2h+1)$
put the row-$r$ label at $h$ if $r\ge2$ and the blank otherwise.
The resulting word is square-free, and rule~\ref{local} holds
since the first two transitions are idle and both counters
start at zero.

Lemma~\ref{gridlemma} proves rule~\ref{shape}. By
Lemma~\ref{overlap}'s uniqueness argument, the phase used in
rule~\ref{row} identifies the true levels. At $p=2$ put $r=t+3$.
A parent $2^{r+1}(2h+1)$ has children at distance $2^r$ on either
side, with row indices $2h,2h+1$. In grid coordinates the distances
are four, and successive parents are sixteen apart. Thus the
actual computation satisfies all the row tests.

For rule~\ref{equal} let $W$ be the window length and $\Delta$
the difference of the starts of $B$ and $A$. The $512$ grid entries
are spaced by $2^{t+1}=2^r/4$, so $W\ge96\cdot2^r$.
Assume $\Delta\ne0$. For each prime put $v=\nu_p(\Delta)$ and set
\[
             D=\begin{cases}
                2^v & p=2,\\
                3^{v+1} & p=3.
             \end{cases}
\]
We claim $W<96D$. Otherwise take the first $96D$ positions
in $A$ and inspect the $96$ multiples of $D$. At the corresponding
pair of positions one valuation equals $v$ and the other is
larger. For $p=2$ this follows by parity after division by $2^v$.
For $p=3$ the position in $A$ already has the higher valuation.
Equal colors require the larger valuation to be at least $v+4$.
Since $p^{v+4}\ge16D$, at most six positions on each side
qualify. This leaves at least $84$ discrepancies, exceeding $64$.

Consequently $2^{r+1}\mid\Delta$. Also $3^{v+1}>2^r$ for
$v=\nu_3(\Delta)$. As $D_r$ is a power of three at most $2^r$,
it divides $3^v$. Each child thus remains on the same row and
its row index changes by $\Delta/2^{r+1}$, a multiple of $D_r$.
This proves the required equality of labels.

\section{Extracting a computation from an arbitrary avoider}\label{reverse}

Let $x$ be a two-sided avoiding word. By rule~\ref{local} and
Lemma~\ref{overlap}, the first four levels of both projections
are fixed globally. The blank labels and the prescribed rows $2,3$ are correct.
In particular the step $2\to3$ is valid. Both transitions are
the prescribed successive idle transitions, the digits are all
one, and \eqref{carry} holds with $A=2$, $B=1$ and zero carries.
The third coordinate is cyclic modulo five everywhere.

Maintain fixed levels up to powers $P=2^n$ and $Q=3^m$, starting
at $n=m=4$. Always multiply the smaller power by its prime. The
additional invariant below controls the labels, since the common
gaps of a discrepancy test must agree in the full alphabet.
\begin{quote}
For each $2\le r\le n-2$ there is a power $S_r$ of three dividing
$Q$, with $S_r\le6\cdot2^{r+1}$. On positions of exact $2$-level
$r$, the labels agree under every shift divisible by
$5\cdot2^{r+1}S_r$.
\end{quote}
Initially only $r=2$ is required and $S_2=1$ works. An exact
level below $n$ is measured relative to the current $2$-phase.
Refining the phase preserves all such levels.

\subsection*{One bound on all discrepancies}

Let $L=p^a=\min(P,Q)$ be the power to refine and let
$T=\max(P,Q)$. Compare any window $A$ of length $64L$ to the
windows $C,D$ obtained by shifting it by $\delta,p\delta$,
respectively, where
\[
                        \delta=5p^{a-4}T .
\]
We may also include a fourth window $B$ shifted from $A$ by
any multiple of $5PQ$. Every shift used is divisible by
$5(P/16)(Q/81)$.

The third coordinates agree. The $3$-colors can disagree only
in the phase class modulo $Q/81$. For the $2$-colors and labels,
put $J=2^{\max(n-9,0)}$. The inequality $P\le2Q$ holds
initially and persists, since $P$ doubles only when $P\le Q$.
All the shifts are multiples of $J$. Outside the phase class
modulo $J$, a position has exact level $r$ with $r+10\le n$.
All its translates have the same level. Its label is blank or
covered by the invariant, with
\[
             S_r\le12\cdot2^r\le12P/1024\le24Q/1024<Q/27.
\]
Both $S_r$ and $Q$ are powers of three, hence $S_r\mid Q/81$,
and the labels agree. All discrepancies lie in just two residue
classes. Since $L\le P\le512J$ and $L\le Q$, their total is at most
\[
                  64(512+81)=37\,952.
\]
For every fourth shift divisible by $5PQ$ the two projected
colors in $A,B$ may differ only in the old phase classes modulo
$P,Q$ respectively. Each class contributes at most $64$ positions.

\subsection*{The full grid in the reverse direction}

Write $b$ for the current phase modulo $L$. Set $t=a-4$ and
$\gamma=t\bmod4$. The shifts to $C,D$ have valuations $t,t+1$
at $p$. For either shift, with valuation $d$, the comparison
keeps precisely the positions $i\equiv b\pmod{p^{d+1}}$ at
which the color in $A$ differs from $d\bmod4$. Indeed, at
these multiples the translated position has exact level $d$.
Below level $d$ the two colors agree, and at level $d$ the
first color fails the selection. This argument uses only
already fixed levels.

Consequently $X\cup Y$ consists of all positions
$i=b+jp^{t+1}$ in $A$. In particular, if such a position is
lost from $X$, it cannot have exact level $t+1$, so $Y$ keeps
it. Among the multiples of
$p^{t+2}$ relative to $b$, choose two successive ones with
multipliers $p-1,p$ modulo $p^2$. They exist since their pattern
repeats every $p^{t+4}=L$ positions and the window has length $64L$.
They have exact levels $t+2,t+3$ and belong to both selections.
Every intervening grid position has exact level $t+1$.
This proves acceptance regardless of the free colors at the
remaining levels. The grid has length $64p^3$.

As $A$ varies, its grids include every interval of that length
in the sequence
\[
                 y_j=\pi_p(x_{b+jp^{t+1}})-(\gamma+1)
                          \quad\text{in }\CC,\qquad j\in\Z .
\]
Its first three levels are already fixed with phase zero.
Rule~\ref{shape} and Lemma~\ref{overlap} give four fixed levels
with some phase $d$ modulo $p^4$. Necessarily $p^3\mid d$.
Indeed, otherwise $v=\nu_p(d)<3$ and at $j=d+p^{v+1}$ the
old prescription gives $v$ while the new one gives $v+1$.
Thus
\[
                        b'=b+p^{t+1}d
\]
agrees with $b$ modulo $L$. It fixes the first $a+1$ levels of
the original sequence. Outside the grid the lower levels are
unchanged, and inside it the four normalized levels correspond
exactly to levels $t+1,\ldots,t+4$. This proves the refinement.

\subsection*{Fixing the new labels and checking the rows}

If $p=3$, the invariant persists without new label requirements.
For $p=2$, the children in the grid are precisely the positions
at original level $n-1$, and the parents are those at level $n$
in the refined phase. Each child can be put in the interior of a
tested grid by moving $A$.

Set $S_{n-1}=Q$. We have $Q\le6P$ at a refinement of $P$,
since initially $81\le6\cdot16$ and a refinement of $Q$ triples
a number smaller than $P$. The preceding bounds apply to every fourth shift divisible by
$5PQ$. Rule~\ref{equal} therefore enforces the invariant for all
new children.

Rule~\ref{row} enforces the computation between rows $n-1$ and
$n$. Every pair of consecutive children occurs in a common tested
grid, so their transitions agree. Each parent lies between two
children, and these pairs partition the ordered lower row. Every
parent, its children and the next parent occur together in some
grid, giving all required checks.

\paragraph{Finite extraction.}
Fix an arbitrary number $t$ of transitions to verify and put
$R=t+2$. Refine until $n\ge R+2$. For example $2(R+2)$ refinements suffice. Indeed $Q\le6P$
implies $m\le n+3$, and each refinement increases $m+n$ by one. By this point all rows $2,\ldots,R$ have a common
transition within each row and satisfy the checks between rows.
In particular we have refined far enough to obtain periodicity
also for the final row.

The positions of exact $2$-level $r$ in the original word are
spaced by $2^{r+1}$. A shift by $5Q$ in the \emph{row index}
therefore gives a shift of $5Q\,2^{r+1}$ in the original word.
Since $S_r\mid Q$, the invariant gives a common row period
$m=5Q$ for all the required labels, including both carries.
The origins of the rows can be chosen independently since
\eqref{periodcount} uses arbitrary intervals. Lemma~\ref{run}
gives a legal computation of length $t$ starting at zero.
As $t$ was arbitrary, the deterministic machine never halts.
This proves Theorem~\ref{main}.

\section{Encoding a large alphabet by ternary words}\label{alphabet}

A code is a uniform morphism injective on letters. Its letter images
are called blocks. It is \emph{synchronizing} if in any concatenation
of blocks every occurrence of a block starts at a block boundary.
Synchronization is preserved by composition of codes. The first
outer block forces its own alignment, and reading the outer blocks
then gives an occurrence of the inner block, which forces the
inner alignment. Block offsets start at zero.

\begin{lemma}[Lifting a square]\label{lift}
Let $c$ be a code of block length $q$. Suppose that for some
$1\le d\le q$ the prefixes of length $d$ distinguish the blocks,
and the suffixes of length $q-d+1$ also distinguish them.
If $c(x)$ contains a square with root length $tq$, $t\ge1$,
then $x$ contains a square with root length $t$.
\end{lemma}
\begin{proof}
Suppose the square begins at offset $j$ of block $i$.
The $t-1$ blocks with numbers $i+1,\ldots,i+t-1$ agree with
their translates by $t$. If $j<d$, the matching suffixes of
blocks $i$ and $i+t$ have length $q-j\ge q-d+1$. Thus the
source square starts at $i$. If $j\ge d$, the matching prefixes
of blocks $i+t$ and $i+2t$ have length $j\ge d$. The source
square starts at $i+1$. This includes $t=1$.
\end{proof}

\subsection*{One local test for both tables}

Let $1\le r\le q$. List the length-$r$ windows starting at offsets
$0,\ldots,q-1$ in every ordered pair of blocks $ab$, including $a=b$.
Check that equal windows have equal offsets. This makes the code
synchronizing, since the initial window of a block has offset zero.
Moreover a square of root length at least $r$ must have root length
divisible by $q$, by comparing the first $r$ symbols of its halves.

For short roots use the same windows, now keeping only those from
pairs $a\ne b$. Let $D$ be the set of their nonempty prefixes,
including the windows themselves. Write $P(z)$ if for every
nonempty suffix of $z$ its first $r$ symbols, or the entire suffix
if shorter, belong to $D$. Define the finite list of candidates
\[
             R=\{u\in D: |u|<r,\ P(uu)\}.
\]
Suppose the source is square-free. Then \emph{every} factor $z$
of its image satisfies $P(z)$. Indeed, each suffix starts at an
offset in a pair of different blocks and the tested prefix fits
in the pair. At the end of a finite source we may temporarily
append a block different from the last. Only adjacent inequality
is needed here. Consequently every root of length below $r$ belongs
to $R$. For longer roots Lemma~\ref{lift} applies whenever its
prefix and suffix conditions hold.

The same definition of $P$ will also serve to test the binary
guards. We never need to infer occurrence from $P(z)$.
Appendix~\ref{finite} gives all finite checks.

\subsection*{A fixed table}

Use the following $18$-uniform code $B$.
\[
\begin{aligned}
0&\longmapsto 010210120102012102,\\
1&\longmapsto 010210121021202102,\\
2&\longmapsto 010212010201202102,\\
3&\longmapsto 010210120212012102,\\
4&\longmapsto 010212012101202102.
\end{aligned}
\]
The prefixes of length ten and suffixes of length nine each
distinguish its blocks. The window check holds with $r=10$.
The corresponding
list $R$ is empty. Hence $B$ is synchronizing and preserves
square-freeness, by the local test and Lemma~\ref{lift} with $d=10$.
The direct check of periods $1,\ldots,9$ even works on all
$25$ pairs, including equal pairs. Thus a square in any infinite
image lifts to a square of strictly smaller period in its source.
As $B(0)$ begins with $0$, the fixed point $B^\omega(0)$
is square-free by descent on the period.

\subsection*{Encoding bit strings with one marker}

\begin{lemma}\label{largecode}
Let $m\ge1$ and let $\Sigma$ have an injective labelling by
$m$-bit strings. There is an effective synchronizing code $g$
from $\Sigma$ to three letters of block length $18(8m+1)$
which preserves square-freeness. Every block begins with $0$.
\end{lemma}
\begin{proof}
Use the length-$8m$ prefix $T$ of $B^\omega(0)$ as a
ternary square-free template.

Read the label of $a$ twice, obtaining $2m$ bits. Split $T$ into
$2m$ consecutive groups of four. In each group whose bit is $1$,
change every $0$ to $3$. Call the result $U_a$. Two observations
suffice.
\begin{itemize}
\item Projecting $3$ to $0$ recovers $T$, so $U_a$ is square-free.
\item Every group originally contains a $0$, since a binary word
of length four contains a square. Thus the presence of $3$ in a
group recovers its bit. Either half of $U_a$ determines $a$.
\end{itemize}
Put $C(a)=4U_a$. The letter $4$ occurs precisely at block starts,
so $C$ is synchronizing. A square avoiding $4$ would lie in one
$U_a$. A square containing $4$ has root length divisible by $8m+1$,
since the two copies of a marker must align. Both the prefixes and
the suffixes of length $4m+1$ distinguish the blocks, so
Lemma~\ref{lift} with $d=4m+1$ gives a source square.
Finally take $g=B\circ C$.
\end{proof}

For a $k$-letter source one can take any positive $m$ with $k\le2^m$,
using the padded binary indices of its letters. The proof needs
neither minimality of $m$ nor a search through square-free words.
Taking the least such $m$ keeps the block length logarithmic in $k$.

\section{Forcing letter images}\label{guards}

Write
\[
             G(A,B)=\{AAB,ABA,BAA,ABB,BAB,BBA\}.
\]
We use the same notation after substituting nonempty words for $A,B$.

\begin{lemma}\label{all}
Every infinite cube-free binary word contains $0110$, $1001$ and
all six words of $G(0,1)$.
\end{lemma}
\begin{proof}
Both bits occur infinitely often and all runs have length one or two.
Suppose one bit, say $0$, eventually has only runs of a fixed length
$a$. A tail then consists of successive groups $0^a1^{b_i}$,
where $b_i\in\{1,2\}$. Two successive values $1,1$ give
$(0^a1)^3$ using the start of the next group. Two successive values
$2,2$ give $(10^a1)^3$ using a preceding $1$ and the start of the
next group. We may ignore the first group. Thus the $b_i$ eventually
alternate, giving a periodic tail and a cube. This contradiction shows
that both run lengths recur for each bit. Isolated bits give $010,101$,
and double runs give $0110,1001$ and their length-three factors.
\end{proof}

Define the $13$-uniform code $h$ by
\[
\begin{aligned}
0&\longmapsto 1001001100101,\\
1&\longmapsto 0011001001101,\\
2&\longmapsto 1001101100101.
\end{aligned}
\]
The order of the three images matters for the orientation check
in Section~\ref{compile}.

\begin{lemma}\label{rigid}
The code $h$ is synchronizing. For every infinite square-free ternary
word $s$, the word $h(s)$ is cube-free. The only pairs of nonempty
words $u,v$ for which all six words of $G(u,v)$ occur in $h(s)$
are $(0,1)$ and $(1,0)$. Both assignments occur.
\end{lemma}
\begin{proof}
The window check of Section~\ref{alphabet} holds with $r=13$.
The prefixes of length five and suffixes of length nine each
distinguish the three blocks. Thus $h$ is synchronizing, and any
square with root length at least $13$ would lift by
Lemma~\ref{lift} with $d=5$.

Use $D,P,R$ from Section~\ref{alphabet} for this table. Every
square root in $h(s)$ belongs to $R$. The finite checks give
\[
  |R|=24,\qquad
  \{(u,v)\in R^2:\ \forall z\in G(u,v),\ P(z)\}
     =\{(0,1),(1,0)\}.
\]
Indeed $G(u,v)$ requires both $uu$ and $vv$, so this is a complete
test for excluding all other assignments. In particular a cube $uuu$
would give the excluded diagonal pair $(u,u)$. Lemma~\ref{all}
now supplies both literal assignments.
\end{proof}

\section{Combining the tests into one ordinary formula}\label{compile}

Let $\mathcal T$ be a finite family of formulas with constants
on a nonempty finite alphabet $\Sigma$. We call each formula a
test. We need only tests whose fragments have a common layout
\[
             d_0\,Y_1\,d_1\,Y_2\,\cdots\,Y_s\,d_s .
\]
The $Y_j$ are distinct variables shared by all fragments of that test.
The $d_i$ are nonempty constant words whose \emph{lengths} are the same
in all fragments of the test but whose contents can vary. Allow $s=0$.
When $s>0$ assume there are at least two fragments. In particular
every discrepancy test of Section~\ref{windows} has this form.

\begin{theorem}\label{compiler}
There is an effective construction of a single formula $F$ with no
constants, and a binary uniform code $f$ of length $L$ on $\Sigma$,
with the following properties.
\begin{enumerate}
\item If $x$ is infinite and square-free and avoids $\mathcal T$,
then $f(x)$ is cube-free and avoids $F$.
\item Every infinite \emph{cube-free} binary word $w$ avoiding $F$
has a tail $f(x)$ or $\overline{f(x)}$ for some infinite $x$ avoiding
$\mathcal T$. The tail, orientation and $x$ are computable given $w$
as an oracle.
\item $\lambda(F)$ belongs to $\{2,3\}$.
\end{enumerate}
\end{theorem}

The hypothesis in item 2 is sufficient because our final formula
has only triples. Any cube $uuu$ would realize all of them by
sending every variable to $u$, even when the three variable names
in each fragment are distinct. We make no such assumption about
an arbitrary avoider of the intermediate formula $F$.

\subsection*{Binary tests with literal bits}

Compose the code $g$ of Lemma~\ref{largecode} with $h$ on the outside
to get $f=h\circ g$. It is injective on letters and synchronizing
even on arbitrary concatenations. Write $L=13\cdot18(8m+1)$ for its
length. Every $f(a)$ starts with $h(0)$. Its prefix has complement
$\overline{h(0)}=0110110011010$, absent from all nine words
$h(i)h(j)$ by direct inspection. Consequently no complete codeword
in one orientation can occur anywhere in a concatenation of
codewords in the opposite orientation.

Let $H$ consist of the length-$2L$ windows starting at offsets
$0,\ldots,L-1$ of $f(abc)$ and $\overline{f(abc)}$, for all
$a,b,c\in\Sigma$. Form a finite list $\mathcal B$ of binary
tests with constants.
\begin{enumerate}
\item For every proper prefix $u$ of a word in $H$ and bit $b$,
include $ub$ as a one-fragment test if it is not a prefix of any
word in $H$. Remove duplicates.
\item For each test of $\mathcal T$, expand each constant by $f$
and retain its variables.
\end{enumerate}
The common layout property persists. The first step yields at most
$8L^2|\Sigma|^3$ tests, since $|H|\le2L|\Sigma|^3$ and each word
gives at most $4L$ candidates. The list from that step is closed
under complementation.

An infinite word avoids the first group exactly when all its
length-$2L$ windows belong to $H$. Indeed, an illegal window has
a shortest prefix that fails to extend to $H$. Conversely, any
occurrence of such a prefix begins an illegal window.

The first legal window exhibits a whole oriented block starting
at some $s<L$. Now read a length-$2L$ window starting at $s$.
Its orientation is forced by the complete block and its alignment
by synchronization. It therefore supplies the next whole block
in the same orientation. Induction gives a parsed tail at $s$.
This procedure uses only finite searches and successive readings
of the word, and injectivity determines each preimage letter.

In a positive concatenation $f(x)$, a match of an expanded test in
the positive orientation decodes to a match in $x$. Indeed
each occurrence of a complete literal block forces alignment, so
the nonempty image of each variable between two such blocks is a
concatenation of entire blocks. Identical images decode identically.
A complemented match is impossible since each fragment contains a
literal block. Conversely a source match in $x$ gives a match in
$f(x)$ with each variable image of length at least $L$.

\subsection*{Choosing one test with switches}

Write $\mathcal B=(b_0,\ldots,b_{n-1})$. A guarded pair
$X,\widehat X$ consists of two fresh variables with the six
fragments $G(X,\widehat X)$. In the intended binary word the
images of such a pair are opposite bits by Lemma~\ref{rigid}.
A triple of these bit variables says exactly that their values
are not all equal. Conversely, in any infinite cube-free binary
word, every such nonconstant triple is available by Lemma~\ref{all}.

Introduce guarded pairs $S_i,\widehat S_i$ for $0\le i\le n$
and the single endpoint constraint
\[
                            S_n S_0 S_0 .
\]
Use the image of $S_0$ as the reference bit. In the rewritten
fragments of test $b_i$, keep its gap names private to the test
and shared by its rows. At \emph{each occurrence} of a prescribed
literal bit $e$ introduce a fresh guarded pair $D_0,D_1$. Put
$D_e$ at that position and add just one constraint
\[
                           S_i\,\widehat S_{i+1}\,D_1 .
\]
The formula $F$ consists of the rewritten fragments, all guards
and the displayed constraints. Every bit variable occurs in
its guard, and every gap occurs in at least two rows.

In a bit assignment the endpoint constraint forces a first change
of switch. If it occurs between $S_i$ and $S_{i+1}$, the first two
entries of the constraint for $b_i$ are both the reference bit.
Thus all its $D_1$ images are the opposite bit. The literals of
$b_i$ have exactly their prescribed values in the reference
orientation. Conversely, given a matching test $b_i$, change
switches just once, at $i$. For every other test the first two
entries of each constraint already differ, leaving its literals free.
For $n=0$ the endpoint constraint is a cube, as required.

\subsection*{Proof of Theorem~\ref{compiler}}

Suppose first that $x$ is infinite and square-free and avoids
$\mathcal T$. Then $f(x)=h(g(x))$ is cube-free by
Lemmas~\ref{largecode} and~\ref{rigid}. A match of $F$ would
give opposite bit images for all pairs. The first change of switch
would select a test whose literals all have their
prescribed values in the reference orientation. Its rewritten
fragments therefore give a match of that test, possibly with
all literal bits complemented. The forbidden window list is closed
under complementation, and neither orientation of an expanded source
test can match by the parsing argument. This is a contradiction.

Conversely, let $w$ be an infinite cube-free binary word avoiding
$F$. Suppose one binary test has a match in either orientation.
Set the reference accordingly and change switches just at this test. Use the actual literal bits and
gap images of this match for the rewritten test.

For each other test take a single factor of $w$ of the common
rewritten fragment length of that test, counting each gap as
one position. Use this same factor for every fragment of that
test, assigning each literal variable the bit at its position.
The gap positions coincide across the fragments, so their
one-letter images are consistent. Different tests share none
of these variables. Give every partner the opposite bit.
Lemma~\ref{all}
realizes every required guard and constraint triple. This gives
a match of $F$, a contradiction.

In particular no forbidden window occurs. We obtain the asserted
tail and orientation. If $x$ contained any source test, the
expanded match in the tail would give a binary test in that
orientation, already excluded.

Finally, the reference guard contains a fragment beginning with
a square. Thus any infinite ternary square-free word avoids $F$.
For instance $B$ restricted to $0,1,2$ can be iterated on $0$,
since $B(0)$ begins with $0$ and has length greater than one.
No formula is avoidable on a one-letter alphabet. This proves
all three assertions.\hfill$\square$

\section{Replacing every fragment by triples of distinct variables}\label{three}

Let $F_T$ and $f=h\circ g$ be obtained by applying Theorem~\ref{compiler}
to the family in Theorem~\ref{main}. Write $L$ for the length of $f$.
We apply one construction to \emph{all} fragments, including the
switch constraints. A repeated variable of an old fragment will still
have one image, but its different occurrences will appear in
different triples.

When $T$ runs forever, let $w=f(x)$ for the word $x$ of
Section~\ref{positive}. By Theorem~\ref{compiler}, $w$ is cube-free
and avoids $F_T$. Only this binary word requires a recovery argument.

\begin{lemma}\label{transfer}
From $F_T$ and $L$ one can compute a formula $G_T$ whose fragments
each consist of three distinct variables. Each variable occurs at
least twice. The construction has the following properties.
\begin{enumerate}
\item Every recurrent word containing $F_T$ contains $G_T$.
\item If $T$ runs forever, $w$ avoids $G_T$.
\end{enumerate}
Here a word is recurrent if each of its factors occurs infinitely often.
\end{lemma}

\subsection*{Two properties of the binary word}

For item 2, number the positions of $w$ from zero and the source
blocks from one. The row periods satisfy Lemma~\ref{run}.
For $n\ge 4L$ put
\[
 k=\lfloor n/L\rfloor-1,\qquad
 P_p(n)=\max\{p^a:a\ge0,\ 2p^a\le k\}\quad(p=2,3),\qquad
 Q(n)=5L P_2(n)P_3(n).
\]
Here the exponents are integers. Since $k\ge n/(2L)$ and
$P_p(n)>k/(2p)$, we have
\[
       P_p(n)\ge n/(12L),\qquad
       Q(n)>5n^2/(96L)>n^2/(20L).
\]

\paragraph{Equal factors determine a residue.}
All occurrences in $w$ of a fixed factor of length $n$ start at
positions congruent modulo $Q(n)$. Synchronization gives alignment
modulo $L$, and at least $k$ complete codewords identify equal
source windows. Their start difference $\Delta$ is divisible by
five. If $P_p(n)\nmid\Delta$, put $t=\nu_p(\Delta)$. The first
window has an index of valuation exactly $t+1$ because the gaps
between such indices are at most $2p^{t+1}\le2P_p(n)\le k$.
Its translate has valuation $t$. The colors would differ.

\paragraph{A residue determines the letter except in two classes of blocks.}
Suppose two positions agree modulo $Q(n)$. Their offsets in
their blocks agree and their source indices $i,i'$ agree modulo
$5P_2(n)P_3(n)$. Suppose $P_2(n)\nmid i$ and $P_3(n)\nmid i$.
The three ruler coordinates then agree, including both exact
valuations. Put $r=\nu_2(i)$. For $r<2$ both labels are blank.
Otherwise write $i=2^r(2h+1)$ and $i'=2^r(2h'+1)$.
We have $P_3(n)\mid h'-h$ by coprimality. The row period $D_r$
is a power of three and is one or satisfies
\[
            D_r\le2^r/5\le P_2(n)/10\le k/20<P_3(n).
\]
Thus $D_r\mid P_3(n)$ and the two labels coincide. The encoded
letters agree.

\subsection*{Why two contexts suffice}

For each cut we will have many intervals. Require every interval to
have the same prescribed left context $ya$ and the same prescribed
right context $by$. These requirements concern separate factors.
Suppose that two of the intervals have images $e,f'$ and can occur
consecutively in $w$. Thus the five words
\[
             yae,\qquad yaf',\qquad eby,\qquad f'by,\qquad ef'
\]
are factors, with every component nonempty. Put
$n=\min\{|y|,|e|,|f'|\}$. If $n>20L$, then
\begin{equation}\label{grow}
                 \min\{|e|,|f'|\}\ge Q(|y|).
\end{equation}
Indeed, modulo $Q(n)$ the starts of $e,f'$ agree by the two
left contexts. Their exclusive ends also agree by the two right
contexts. Each statement transfers to the occurrence of $ef'$
because $e$ and $f'$ are themselves at least $n$ letters long.
The difference of the two starts in $ef'$ is $|e|$, and the
difference of the two ends is $|f'|$. Thus both lengths are
positive multiples of $Q(n)>n$. It follows that $n=|y|$,
proving \eqref{grow}. Both the start and the end congruences are essential here.

\subsection*{The output formula}

Put the endpoint fragment $S_nS_0S_0$ first, order the remaining
fragments of $F_T$ and insert a fresh variable between each
successive pair to make a word $S$. In any recurrent
word a match of $F_T$ extends to a match of $S$, by placing the
factors in order with nonempty gaps. In any word a match of $S$
restricts to a match of $F_T$. Form the single indexing word
\[
    V=S U_1\cdots U_L S U_{L+1}\cdots U_{2L} S=V_1\cdots V_s .
\]
The $U_i$ are fresh and the three copies of $S$ use the same
variables. Write $\mathcal Y$ for the variables of $V$. Neither
$V$ nor $S$ is a fragment of the output. Compute
\[
   K=12L(s+1),\qquad B=20LK^2,\qquad
   C=1+(s+1)3^B,\qquad N=3^C+1 .
\]
For each cut $c=0,\ldots,s$ use fresh variables $E^c_{ij}$
for $1\le i<j\le N$ and two fresh variables $A_{Y,c},B_{Y,c}$
for every $Y\in\mathcal Y$. The entire formula $G_T$ consists
of the following triples.
\[
\begin{array}{ll}
 E^c_{ij}E^c_{jk}E^c_{kl} & i<j<k<l,\\
 Y A_{Y,c} E^c_{ij},\quad E^c_{ij} B_{Y,c}Y
                   & i<j,\ Y\in\mathcal Y,\\
 E^{c-1}_{hi} V_c E^c_{ij} &h<i<j,\ 1\le c\le s .
\end{array}
\]
The first line joins consecutive intervals. The second gives them
common contexts on both sides. The third crosses one letter of
$V$. All names within a triple are distinct, even if $V$ has
adjacent equal letters. The second line alone ensures that every
variable occurs at least twice.

\subsection*{Lifting a recurrent match}

In a recurrent word containing $F_T$, realize $S$ and place three
copies of its image with gaps of length at least $L$. Split the
gaps into $L$ nonempty pieces each to realize $V$. Take three
disjoint occurrences of this whole image of $V$, with positive
gaps. In the middle occurrence, for each cut $c$ and variable $Y$,
choose the following context images.
\begin{itemize}
\item Use for $A_{Y,c}$ the interval from the end of one image of
$Y$ in the first occurrence up to cut $c$ in the middle one.
\item Use for $B_{Y,c}$ the interval from that cut up to the start
of one image of $Y$ in the last occurrence.
\end{itemize}
Take $N$ disjoint copies of the entire extended factor and write
$p_{i,c}$ for the position of cut $c$ in the middle occurrence
of copy $i$. Assign to $E^c_{ij}$ the interval $[p_{i,c},p_{j,c})$
of the host. The path triples concatenate adjacent intervals.
The chosen contexts are present at both ends. Finally the last
line reads the interval $[p_{h,c-1},p_{j,c})$ with the required
image of $V_c$ between $p_{i,c-1}$ and $p_{i,c}$.
This proves the first assertion of Lemma~\ref{transfer}.

\subsection*{Finding one path for all cuts}

Suppose a substitution $\sigma$ matches $G_T$ in $w$. Color
each ordered edge $i<j$ by a special color if
$|\sigma(E^c_{ij})|\ge B$ at every cut. Otherwise use the pair
consisting of the first failing cut $c$ and the short word
$\sigma(E^c_{ij})$. There are at most $C$ colors. We retain the convenient bound
$3^B$ on the number of short words, although $2^B$ suffices here.

There is an increasing three-edge path of one color. Otherwise,
record at each vertex the maximum length of a monochromatic
path ending there in each color, allowing zero. The records have
entries $0,1,2$ and every edge strictly increases the entry of
its own color. This gives $N$ distinct records but at most $3^C$
possibilities. A path whose color includes a short word gives
a cube by the first line of triples. Therefore we have a path
$h<i<j<k$ in the special color.

\subsection*{Recovering the original fragments}

Put $I_c=\sigma(E^c_{hi})$, $J_c=\sigma(E^c_{ij})$ for all cuts.
The path and crossing triples give the factors
\[
          I_cJ_c\quad(0\le c\le s),\qquad
          I_{c-1}\sigma(V_c)J_c\quad(1\le c\le s).
\]
Set $M=\max_{Y\in\mathcal Y}|\sigma(Y)|$ and $m=KM$.
In fact $|I_c|,|J_c|\ge m$ for every $c$. If $M\le20LK$,
this follows from $B=20LK^2$. Otherwise use a maximizing $Y$
in the second line of triples. The selected images occur
consecutively and both have the two specified contexts.
Equation~\eqref{grow} gives
\[
        \min\{|I_c|,|J_c|\}\ge Q(M)>M^2/(20L)>KM.
\]

Modulo $Q(m)$ the exclusive end of $I_c$ and start of $J_c$ have
the same fixed residue $\beta_c$. Hence
\[
                 \beta_c\equiv\beta_{c-1}+|\sigma(V_c)|
                                   \pmod{Q(m)} .
\]
Place $\sigma(V)$ provisionally at a nonnegative position with
residue $\beta_0$. Every piece $\sigma(V_c)$ individually occurs
in $w$ in its prescribed residue class.

The entire span has length at most $sM$ and thus meets at most
$sM$ consecutive blocks. For each $p=2,3$ we have
$P_p(m)\ge m/(12L)=(s+1)M$. At most one block index in this span
is divisible by $P_p(m)$ for each $p$. Outside these at most two
exceptional blocks all letters agree with $w$ by the second
residue property. The three copies of $\sigma(S)$ are separated
by gaps of at least $L$ letters. No block of length $L$
can meet two copies. One copy is intact, so $\sigma(S)$ occurs in
$w$. This gives a match of $F_T$ in $w$, a contradiction.
This proves Lemma~\ref{transfer}.\hfill$\square$

\subsection*{The ternary bound uses just three cuts}

The endpoint fragment gives two consecutive copies of $A=S_0$
in $V$. Let $c$ be their middle cut. We use seven vertices, numbered
locally from $0$ through $6$. In the following table, $ij$ in row $d$
stands for $E^{c+d}_{ij}$. The letters above the entries are local
variable names. Set $F=A_{A,c}$, the left context variable of $A$.
\[
\begin{array}{c|cccc}
 d & B&C&D&E\\ \hline
 0 &12&23&34&45
\end{array}
\qquad
\begin{array}{c|ccc}
 d &G&H&I\\ \hline
 -1 &01&13&34
\end{array}
\qquad
\begin{array}{c|cccc}
 d &J&K&L&M\\ \hline
 +1 &23&34&45&56
\end{array}
\]
Every $G_T$ thus contains the same formula $\mathcal H$ on thirteen
variables. Write $\mathcal H_0$ for its first twelve fragments.
\begin{center}\ttfamily
BCD.CDE.AFC.AFD.AFE.GAB.HAD.IAE.BAJ.CAK.DAL.EAM.\\
GHI.JKL.KLM
\end{center}
The first two triples are paths at $c$. The next three give the
common left context $AF$. Seven crossings use the two copies of $A$.
For instance, \texttt{HAD} crosses from $13$ to $34$ and
\texttt{DAL} from $34$ to $45$. The final three paths ensure that
each variable occurs in at least two distinct fragments.

Lemma~\ref{cutlemma} in Appendix~\ref{cutproof} shows that the
ternary Thue--Morse word avoids even $\mathcal H_0$. A match of $G_T$
would restrict to a match of $\mathcal H_0$, so this one word
avoids $G_T$ for every $T$.

\section{Completing the reduction}\label{conclude}

We first record a fact about finite factors. Every infinite word
$w$ over a finite alphabet admits a recurrent infinite word $v$
whose factors all occur in $w$. Here is a proof using just
finitely branching trees and finite sets of words at each length.

Enumerate the nonempty finite words as $u_0,u_1,\ldots$.
Start with $D_0=\Fac(w)$. Given $D_i$, delete every word containing
$u_i$ if the remaining set still contains arbitrarily long words.
Otherwise do nothing. Call the result $D_{i+1}$. These sets are
decreasing, closed under taking factors, and contain a word of
each length. At each fixed length they are finite and nonempty,
so their intersection $D$ contains a word of every length.
The tree of prefixes in $D$ therefore has an infinite branch $v$.
Every factor of $v$ belongs to $D$. If $u_i$ occurs in $v$, it
was never deleted. Thus the words of $D_i$ avoiding $u_i$ had
bounded length when its deletion was considered. Every sufficiently
long factor of $v$ contains $u_i$, proving recurrence.

If $T$ runs forever, Lemma~\ref{transfer} gives a binary avoider of
$G_T$. Conversely suppose some infinite binary word $w$ avoids $G_T$.
Such a word is cube-free, since sending all variables to the root
of a cube would realize every triple. Take $v$ as above. It is
cube-free and still avoids $G_T$.
By Lemma~\ref{transfer} (item 1) it avoids $F_T$. Theorem~\ref{compiler}
then gives an infinite source word avoiding the family of
Theorem~\ref{main}. Consequently $T$ runs forever.

The common subformula $\mathcal H$ gives the ternary upper bound
in both cases, and a unary word contains every formula. This
proves the index dichotomy.

For completeness, nonhalting for the machine model used here is
$\Pi^0_1$-complete. For undecidability see
\cite[Theorem~6]{CM}. A prescribed initial configuration there
can be prepared by finitely many instructions from zero, and our
branch instruction permits both targets to be specified. To see the many-one hardness directly,
simulate a deterministic Turing machine by a finite number of
registers. Store the scanned symbol in the control and each side
of the tape as a stack of nonzero base-$b$ digits, with the top
least significant. Use $b$ larger than the tape alphabet.
A push multiplies by $b$ and adds a digit. A pop divides by $b$
and reads the remainder, with an empty stack giving a blank.
Auxiliary registers allow these operations by finite loops of
increments and conditional decrements.

Represent the registers $r_i$ by $\prod_i p_i^{r_i}$ for distinct
primes $p_i$ in the first counter, starting at one, and keep the
second counter for temporary storage. To increment a register,
multiply by its prime by transferring units to the temporary
counter with the specified multiplier, then transfer back.
For a conditional decrement, divide by the prime using the
temporary counter for the quotient and the control for the
remainder. A zero remainder gives a positive register and we
keep the quotient. Otherwise restore the original product and
take the zero branch. Each operation terminates. The finite
initialization, including the input, can be built into the
control starting with both counters zero. This preserves
nonhalting.

Finally $2$-avoidability is in $\Pi^0_1$. For each length one can
decide whether any binary word of that length avoids a given
formula by finite search. In a finite match each variable image
has length at most that of the word. Arbitrarily long avoiding
words exist exactly when an infinite one does, by the finitely
branching tree of avoiding prefixes. This proves
Theorem~\ref{results}.\hfill$\square$

\begin{corollary}
Even for formulas of the restricted form of Theorem~\ref{results}
promised to have index two or three, there is no computable bound,
as a function of the whole formula, on the shortest length at
which all binary words contain it in the index-three case.
\end{corollary}
\begin{proof}
Such a bound would decide between the two indices by testing all
lengths through the bound. Applying this to $G_T$ would decide
halting.
\end{proof}

\paragraph{Size and effectiveness.}
The recurrence argument concerns existence. It does not require
computing a recurrent word from a given avoider. The construction
does not impose a uniform bound on the total number of occurrences
of one variable across different fragments.
The number of fragments is enormous even for small machines.
The construction is intended as an effective reduction. We have
not materialized its output for any machine.

\section{Excluding morphic avoiders}\label{morphic}

A morphic word is the image $h(\tau^\omega(a))$ of a pure
morphic word. We allow erasing morphisms whenever the limit by
prefixes exists and the output is infinite. We prove a stronger
statement involving factors instead of prefixes.

\begin{theorem}\label{noMorph}
Let $G_T$ be the formula of Theorem~\ref{results}. Let $P_T$
be the single pattern obtained by joining successive fragments
of $G_T$ with distinct fresh variables. The following hold.
\begin{enumerate}
\item $P_T$ is $2$-avoidable exactly when $T$ runs forever.
\item No infinite binary avoider of $G_T$ or $P_T$ contains all
the words $h(\tau^t(a))$, $t\ge0$, for any finite alphabet,
morphisms $\tau,h$ and letter $a$ for which these words have
unbounded lengths.
\end{enumerate}
\end{theorem}

A match of the pattern gives a match of the formula. In a recurrent
word the converse holds by placing the fragment images in order
with nonempty gaps. Passing to a recurrent word with a subset of
the factors proves the first assertion by Theorem~\ref{results}.

\subsection*{Repetitions in a recurrent avoider}

\begin{lemma}\label{sep}
Let $w$ be any recurrent binary word avoiding $G_T$. Put $K=400L$
with $L$ the binary code length. If equal factors of length $n\ge K$
start at $i<j$, then
\[
                            n^2\le K(j-i).
\]
\end{lemma}
\begin{proof}
The word $w$ is cube-free and by Lemma~\ref{transfer} avoids $F_T$.
Theorem~\ref{compiler} gives a parsed tail starting at $s<L$,
with decoded source $x$ avoiding the family of Section~\ref{rules}.
This source is recurrent. Indeed, the encoding of any nonempty
source factor recurs arbitrarily far in that tail. Every such
occurrence is aligned by synchronization, so it decodes to the
same source factor.

Extend $x$ to a two-sided word having the same factors. To do so,
center increasingly long prefixes at occurrences of their starts
arbitrarily far to the right, and pass to a diagonal limit.
Recurrence ensures sufficient left context, and the whole right
half of the limit is $x$. Apply the refinement of
Section~\ref{reverse} to this extension.

Consider equal length-$k$ source factors at distance $d>0$, with
$k\ge12$. For each $p$ take the largest power $p^a$ with
$2p^a<k$. Refine until at least $a+1$ levels of this ruler are
fixed, which is possible by the balance of the two powers.
If $p^a\nmid d$, let $t=\nu_p(d)<a$. The first factor contains
a position at level $t+1$ relative to the current phase, since
the gaps are at most $2p^{t+1}<k$. Its translate has level $t$,
a contradiction. The two powers thus divide $d$ and each is
at least $k/(2p)$. Coprimality gives $k^2\le24d$.

Drop $s$ bits from the beginning of both equal binary factors.
They now lie in the parsed tail, where synchronization forces the
same offset. They give equal source factors of length
$k=\lfloor(n-s)/L\rfloor-1\ge12$ at distance $d=(j-i)/L$.
Since $n\le2kL$, even the weaker estimate $k^2\le100d$ gives
the stated bound.
\end{proof}

\begin{corollary}\label{complexity}
Every binary avoider of $G_T$ or $P_T$, recurrent or otherwise,
has at least $\lfloor n^2/K\rfloor$ distinct length-$n$ factors
for $n\ge K$, with $K=400L$.
\end{corollary}
\begin{proof}
Pass to a recurrent word whose factors occur in the given word.
It avoids $G_T$ in either case. By Lemma~\ref{sep} the factors
beginning at its first $\lfloor n^2/K\rfloor$ positions are
pairwise distinct.
\end{proof}

\subsection*{A growing letter must duplicate}

Suppose a binary word $w$ contains all the factors
$z_t(a)=h(\tau^t(a))$ with unbounded lengths. Suppose further
that $w$ avoids some fixed integer power, meaning that for some
$N$ it has no factor $u^N$ with $u$ nonempty. This holds for
a $G_T$-avoider with $N=3$ and for a $P_T$-avoider with
$N=|P_T|$, by the constant substitution.

Call $c$ growing if the lengths $|z_t(c)|$ are unbounded, and
bounded otherwise. Say $c$ reaches $d$ if $d$ occurs in some
$\tau^t(c)$, possibly with $t=0$. Every output of a letter
reachable from $a$ occurs in $w$. A bounded letter reaches only
bounded letters.

\begin{lemma}\label{branch}
Some growing $c$ reachable from $a$ occurs at least twice in
$\tau^q(c)$ for some $q>0$.
\end{lemma}
\begin{proof}
Among the growing letters reachable from $a$ choose $c$ with
the fewest reachable letters. Every growing letter reachable
from $c$ reaches $c$ in turn, by minimality. At least one letter
of $\tau(c)$ grows since otherwise $c$ would be bounded. Hence
$c$ occurs in $\tau^l(c)$ for some $l>0$.

Suppose no iterate contains two copies of $c$. Whenever
$\tau^m(c)=U c V$, all letters of $UV$ must be bounded.
Indeed, a growing letter $d$ there would reach $c$ in, say,
$r$ steps. Then both $c$ and $d$ yield a copy of $c$ after
$m+r$ steps. From $c$ one goes first to $d$, then to $c$.
From $d$ one goes first to $c$, then around the $m$-step loop.
This gives two copies at depth $2m+r$.

At time $t$ record $t\bmod l$ and the tuple of words $z_t(d)$
for all bounded letters $d$. There are finitely many records.
One record occurs with unbounded $|z_t(c)|$, so we may choose
two of its times $i<i+m$ with $|z_i(c)|<|z_{i+m}(c)|$.
As $l\mid m$, write $\tau^m(c)=U c V$. The outputs of all bounded
letters agree at those two times. They evolve using only bounded
letters, so they agree at every time $i+jm$ with their values at $i$.
Consequently
\[
 z_{i+(j+1)m}(c)=P\,z_{i+jm}(c)\,S,\qquad
 P=h(\tau^i(U)),\quad S=h(\tau^i(V)).
\]
At least one of $P,S$ is nonempty, and its $N$th power occurs
in $w$. This contradiction proves the lemma.
\end{proof}

\subsection*{Two copies suffice}

Take $c,q$ from Lemma~\ref{branch}. Choose $b$ with
$z_b(c)\ne\eps$ and set $U_n=z_{b+qn}(c)$. In each $U_{n+1}$
there are disjoint copies of $U_n$, so we can write
\[
                        U_{n+1}=A_n U_n B_n U_n C_n .
\]
This holds even if some of the intervening words are empty.

We construct a recurrent word $v$ all of whose factors occur
in $w$. Put $V_0=U_0$ and $V_{n+1}=V_n B_n U_n C_n$. Then $V_n$
is a suffix of $U_n$, and the $V_n$ are strictly increasing
prefixes of a word $v$. Every factor of $v$ lies in some $V_n$
and therefore in every later $U_j$. Each $U_j$ occurs in $v$
at or beyond position $|V_j|$, by the second copy. This proves
recurrence and shows that every $U_j$ occurs in $v$.

If $w$ avoids either $G_T$ or $P_T$, so does $v$. By recurrence
it avoids $G_T$ in either case. Put $u_n=|U_n|$. We have
$u_{n+1}\ge2u_n$, but also $u_n\le C D^n$ for suitable constants,
since the maximum length of a letter image gives an exponential
upper bound on the growth of a morphism. For arbitrarily large
$n$ we have $u_{n+1}\le 2D u_n$, since otherwise the exponential
upper bound would fail. At such a step the two copies of $U_n$
in $U_{n+1}$ occur in $v$ at distance at most $2D u_n$.
Lemma~\ref{sep} gives $u_n^2\le2K D u_n$ for arbitrarily large
$u_n$, a contradiction. This proves Theorem~\ref{noMorph}.
\hfill$\square$

\begin{corollary}\label{julien}
There is a $2$-avoidable formula made of triples of distinct
variables with no morphic binary avoider. There is also a single
$2$-avoidable pattern with no morphic binary avoider.
\end{corollary}
\begin{proof}
Use the one-instruction program that increments the first counter
and jumps back to itself. For any morphic output
$h(\tau^\omega(a))$ the words $h(\tau^t(a))$ are prefixes with
unbounded lengths. Theorem~\ref{noMorph} rules this out for both
constructions. A unary word realizes every pattern, so the pattern
has index two. This disproves the morphic-witness statement as
formulated in Ochem~\cite[p.~10, Conjecture~5]{HDR}.
\end{proof}

\paragraph{Size of the example.}
The implementation adds a halt address to the one-instruction
program before inserting the clock. Of the six resulting states,
five have one outgoing transition each and one has none.
With two bits and two carries per label, the alphabet sizes are
\[
             |\Lambda|=1+5\cdot4\cdot8^2=1281,\qquad
             |\Sigma|=80\cdot1281=102480 .
\]
Thus $m=17$, $L=13\cdot18(8m+1)=32058$ and $K=12823200$
in Lemma~\ref{sep}. These numbers describe the encoding and
its separation bound. The final formula is far larger.

\appendix
\section{Reproducing the finite checks}\label{finite}

Run \texttt{python3 verify\_codes.py} without optimization. The
following instructions also specify the checks independently.
For a word $w$, use half-open intervals $w[i:j]$ with zero-based
positions. In the table $q$ is the block length, $d$ the prefix
length in Lemma~\ref{lift}, and $r$ the length of an alignment
window. The two columns of distinct window counts use all block
pairs and unequal pairs, respectively.
\[
\begin{array}{c|rrr|r|rr|rrr}
    &q&d&r&\text{windows}&\multicolumn{2}{c|}{\text{distinct}}
         &|D|&|\{u\in D:|u|<r\}|&|R|\\
    &&&&&\text{all}&\text{unequal}&&&\\ \hline
 B   &18&10&10&450&70&70&351&281&0\\
 h   &13&5&13&117&66&57&328&271&24
\end{array}
\]

\paragraph{Alignment.}
For each row check that the prefixes of length $d$ are pairwise
distinct and likewise the suffixes of length $q-d+1$. For each
ordered pair $a,b$ of blocks and $0\le i<q$, record
$(ab)[i:i+r]$ with value $i$. Check that no word receives two
values. In the binary case check the complement of the first image
is absent from every pair, including equal pairs.

\paragraph{Square roots.}
Build $D$ by taking each recorded window from an unequal pair
and inserting all its nonempty prefixes. For a word $z$ test
$P(z)$ by checking the following memberships.
\[
      z[i:\min(i+r,|z|)]\in D\qquad (0\le i<|z|).
\]
For each $u\in D$ with $|u|<r$, keep $u$ if $P(uu)$ holds.
For $B$ none survive. For $h$ the survivors are
\[
\begin{array}{l}
0,\ 1,\ 01,\ 10,\ 001,\ 011,\ 100,\ 110,\ 0110,\ 1001,\\
011001,\ 101100,\ 110010,\ 0011011,\ 0100110,\ 0110010,\ 0110110,\\
1001101,\ 1011001,\ 1101100,\ 010011001,\ 100110010,\ 0110010011,\ 1100100110 .
\end{array}
\]

\paragraph{Guard test.}
For each of the $24^2$ ordered pairs of entries check $P(z)$
for every $z\in G(u,v)$. Only $(0,1)$ and $(1,0)$ pass all six
checks. For a formal proof the list need only cover the possible
roots. It suffices to check membership in the displayed list
whenever a candidate passes, without counting distinct entries.
An independent check uses the twelve three-block images with
unequal neighbors. Every square of period at most twelve fits in
three blocks when it starts in the first. Its last position is
at most $12+24-1=35$ in zero-based indexing.

\section{A common ternary avoider}\label{cutproof}

\begin{lemma}\label{cutlemma}
The formulas $\mathcal H_0$ and $\mathcal H$ of Section~\ref{three}
both have index three. Both are avoided by the ternary Thue--Morse
word $t$, the fixed point beginning with $0$ of the morphism
$\varphi$ with images $012,02,1$, respectively.
\end{lemma}
\begin{proof}
In any infinite binary word take seven disjoint copies of a common
length-$20$ factor. Split this factor into five blocks of length four.
Each contains one of $00,11,0101,1010$, so two blocks contain
the same square $uu$. Mark the center of the later of these two
squares in each copy, giving cuts $p_0<\cdots<p_6$.

Set $A=u$. Use for $AF$ the interval from the start of the first
chosen square to the marked center. Thus $F$ is nonempty and the
same in all seven copies. For edge $ij$ in row $d$ take the interval
$[p_i+d|u|,p_j+d|u|)$. Paths concatenate adjacent intervals, the
context $AF$ precedes each middle interval, and each crossing fills
one half of a marked square. This realizes $\mathcal H$.

For the upper bound delete the seven exterior variables from
$\mathcal H_0$. It suffices to exclude the resulting formula
\[
 \mathcal J=\texttt{BCD.CDE.AFC.AFD.AFE.AB.AD.AE.BA.CA.DA.EA}.
\]

\paragraph{Reading the binary word.}
Let $e$ be binary Thue--Morse, with $e_0=0$, $e_{2i}=e_i$ and
$e_{2i+1}=1-e_i$. Then
\[
                    t_i=1+e_i-e_{i+1}.
\]
Indeed, define $t$ for the moment by this identity. The zeros of
$e$ occur at $z_i=2i+e_i$. The gap $z_{i+1}-z_i=3-t_i$ is
$3,2$ or $1$, giving the respective words $012,02,1$ in $t$ on
$[z_i,z_{i+1})$. Thus $t=\varphi(t)$ and $t_0=0$.

Regard a factor of $t$ on $[i,j)$ as going from bit $e_i$ to bit
$e_j$. A $0$ goes from $0$ to $1$, a $2$ from $1$ to $0$, and a
$1$ preserves the bit. As $e_{2i}\ne e_{2i+1}$, every $1$ in $t$
occurs at an odd position. Hence $11$ is absent. Every nonempty
factor other than the single letter $1$ therefore determines its
entire bit sequence, including both endpoints.

Every length-four factor of $t$ contains a $1$. Otherwise the
corresponding five bits alternate. Taking every other bit gives
three consecutive equal bits in $e$ or its complement, impossible
since every pair $e_{2i},e_{2i+1}$ consists of different bits.

\paragraph{Descent.}
Suppose $\mathcal J$ occurs and minimize $|A|$, identifying
variables with their images. First let $A\ne 1$ go from $s$ to $r$.
We claim $s=r$. If $C,D$ both differ from $1$, use $CA,AD$ and
$CD$. If $C=1$, then $B,D\ne 1$, so $BA,AD$ put the end of $B$
at $s$ and the start of $D$ at $r$. In $BCD$ the intervening $1$
preserves the bit. Similarly, if $D=1$, use $CA,AE$ and $CDE$.

The pairs with $A$ make $B,D,E$ loops at $s$ whenever they
differ from $1$. At least one of $D,E$ differs from $1$.
Thus $AFD,AFE$ force $F$ to go from $s$ to $s$. Then $AFC,CA$
give the same conclusion for $C$ if $C\ne1$. No fragment can
have all images equal to $1$, since $11$ is absent. Thus in
each fragment every variable boundary is at bit $s$, including
the boundaries of images equal to $1$.

Decode each image by the gaps $d$ between successive visits to
$s$, reading $3-d$ if $s=0$ and $d-1$ if $s=1$. This gives
factors of $t$ in both cases, since the ones of $e$ occur at
$2i+1-e_i$, with gaps $1+t_i$. Each image determines the same
bit sequence at every occurrence with initial bit $s$. Decoding
respects concatenation at these boundaries and gives a nonempty
word for each variable. It shortens $A$, which visits the other
bit. This contradicts minimality.

\paragraph{The case $A=1$.}
By $BA,CA,DA,AD,AE$, the last letters of $B,C,D$ and the first
letters of $D,E$ lie in $\{0,2\}$. In particular $C,D,E$ all
differ from $1$. In $AFC,AFD,AFE$ the common prefix $AF$ fixes
the bit at its end, since $|AF|\ge2$. Thus $C,D,E$ start at
the same bit, and $CDE$ makes $C,D$ loops.

Consider the middle image in each of $BCD$ and $CDE$. It is a
loop flanked by two letters in $\{0,2\}$. If it contained no
$1$, its length would be even, since each letter flips the bit.
Together with its two neighbors it would give at least four
consecutive letters outside $1$, impossible. Thus both $C$ and $D$
contain $1$, so their occurrences have fixed parity. By $CA$ the
end cut of $C$ is odd, whereas by $AD$ the start of $D$ is even.
This contradicts $CD$.
\end{proof}

\paragraph{Minimality for this word.}
After deletion of any one of the twelve triples of $\mathcal H_0$,
the other fourteen triples of $\mathcal H$ occur simultaneously
in the prefix $\varphi^5(0)$ of length $48$. The row labelled by
the deleted triple gives the images of $A$ through $M$.
\begin{center}
\small\ttfamily\setlength{\tabcolsep}{4pt}
\begin{tabular}{l|*{13}{c}}
 & A&B&C&D&E&F&G&H&I&J&K&L&M\\ \hline
BCD & 0 & 1 & 1 & 2 & 1 & 210 & 1 & 2 & 1 & 20 & 1 & 2 & 1 \\
CDE & 0 & 1 & 2 & 1 & 1 & 210 & 1 & 2 & 1 & 20 & 1 & 2 & 1 \\
AFC & 1 & 2 & 0 & 210 & 2 & 01 & 0 & 210 & 20 & 01 & 20 & 21 & 0 \\
AFD & 1 & 2 & 0 & 2 & 0 & 2 & 0 & 20 & 12 & 0 & 2 & 0 & 2 \\
AFE & 1 & 2 & 012 & 0 & 2 & 02 & 0 & 2 & 0 & 012 & 0 & 2 & 0 \\
GAB & 012 & 2 & 02 & 1 & 02 & 102012 & 0 & 1 & 2 & 02 & 1 & 0 & 1 \\
HAD & 0 & 2 & 1 & 012 & 1 & 2 & 1 & 0 & 1 & 210 & 1 & 2 & 1 \\
IAE & 0 & 2 & 02 & 1 & 02 & 12 & 1 & 2 & 0 & 210 & 1 & 2 & 1 \\
BAJ & 0 & 20 & 1 & 2 & 1 & 210 & 1 & 2 & 1 & 0 & 1 & 2 & 1 \\
CAK & 1 & 2 & 1 & 02 & 0 & 2 & 0 & 12 & 02 & 02 & 1 & 0 & 2 \\
DAL & 02 & 012 & 1 & 0 & 1 & 012 & 1 & 21 & 012 & 1 & 0 & 2 & 0 \\
EAM & 012 & 1 & 0121 & 02 & 0 & 021 & 1 & 2 & 1 & 1 & 0 & 1 & 2 \\
\end{tabular}
\end{center}
Thus $\mathcal H_0$ is minimal under fragment deletion for
avoidance by $t$. The same holds for $\mathcal H$ among selections
in which every used variable occurs in two distinct fragments.
Indeed, retaining $\mathcal H_0$ forces \texttt{GHI}, \texttt{JKL}
and \texttt{KLM} through $G,J,M$, respectively.

\section{The Lean statements}\label{verification}

The sources are included with the article and are available at
\href{https://github.com/PascalOchem/index_indecide/tree/0637579382bfa8453ceafd8eb2b04c07af95106a}{\texttt{PascalOchem/index\_indecide}, revision \texttt{0637579}}.
They use Lean 4.19.0 and its standard library.
Running \texttt{python3 check.py} builds the complete dependency graph
in a fresh directory. The explicit input of \texttt{Program.lean}
is a list of instructions with natural-number targets. Execution
starts at address zero with both counters zero. A target outside
the list halts the machine. The translation to a machine with
finitely many control states identifies all such targets with
one halting state.

In the namespace \texttt{RowCounts.Program}, the principal
statements for a program $p$ are as follows. Here \texttt{formula}
is the actual function producing a finite list of fragments.
\begin{description}[leftmargin=2em,style=nextline]
\item[\texttt{proper}] Every fragment has three pairwise distinct
variables, and every variable used belongs to two distinct fragments.
\item[\texttt{binary}] An infinite binary word avoiding
\texttt{formula $p$} exists exactly when $p$ does not halt.
\item[\texttt{index}] The least alphabet size is two in the
nonhalting case and three in the halting case.
\item[\texttt{finite\_obstruction}] Halting is equivalent to
failure of the finite binary avoidance test at some length.
\end{description}

\texttt{Numeric.lean} goes one step further. The function
\texttt{triples} removes duplicate fragments and renumbers the
variables consecutively from zero. It has output type
\texttt{List (List Nat)}. The statements
\texttt{triples\_syntax}, \texttt{triples\_binary} and
\texttt{triples\_index} apply to this normalized output.
The theorem \texttt{triples\_embedding} checks literal inclusion
of all $15$ fragments up to an injective renaming after this
conversion. Theorem \texttt{triples\_ternary} gives the same
explicit avoiding word for every program.
\texttt{Consequences.lean} implements the two transformations
turning an avoidance decision or a bound on finite obstructions
into a decision for halting. \texttt{Examples.lean} verifies the
index for a loop, a halting branch program and out-of-range jumps.

The equivalence is proved for the function itself, without
evaluating it on an example. The syntax uses lists, so two equal
fragments can occur several times. Matches impose the same
requirement on each copy. In the definition of \texttt{Twice}
the witnesses must be unequal as words.

\paragraph{How the pieces fit together.}
\texttt{DecideList.lean} proves that the two Boolean checks on
a two-sided word imply nonhalting. \texttt{PassForward.lean}
proves that the explicitly constructed one-sided source passes
the tests. \texttt{TwoSided.lean} transfers avoidance between
the two conventions. \texttt{RuleEncoding.lean} connects the tests
to one ordinary formula with the required triples, including the
recurrent extraction and ternary upper bound. These implications
are composed in \texttt{Reduction.lean}. In \texttt{Theorem.lean}
the source alphabet is enumerated from the finite program.

\paragraph{The local ternary proof.}
Run \texttt{python3 check.py Ternary} to check the common
subformula independently of the machine simulation. In namespace
\texttt{FixedCut}, \texttt{compiled\_embedding} proves the
inclusion of $\mathcal H$ up to an injective renaming.
Theorems \texttt{index12} and \texttt{index15} verify
Lemma~\ref{cutlemma}. For the lower bound Lean lifts a square
in a recurrent subword by the general cut construction.

The proof that the difference word is the fixed point of
$\varphi$ is in \texttt{ThueFixed.lean}. The alignment and
decoding lemmas are in \texttt{ThueLoops.lean},
\texttt{ThueGaps.lean} and \texttt{ThueJoin.lean}.
The induction on $|A|$ in \texttt{ThueDescent.lean} uses
the exceptional case proved in \texttt{ThueParity.lean}. The statements \texttt{minimal12}
and \texttt{minimal15} in \texttt{ThueMinimal.lean} use the
explicit witnesses above. The independent script
\texttt{verify\_thue.py} reproduces the placement and deletion
checks.

\paragraph{Morphic witnesses.}
\texttt{Cassaigne.lean} defines \texttt{Morph.Tower} using all
finite alphabets presented by a covering list. The iterated outputs
need only occur as factors with unbounded lengths. It proves
\texttt{counterexample} for the formula of the one-instruction
loop. \texttt{Pattern.lean} proves \texttt{pattern\_no\_tower}
and \texttt{pattern\_counterexample} for the joined pattern.
\texttt{Complexity.lean} proves Corollary~\ref{complexity}
by constructing an injective family of factors.
The pattern counterexample uses \texttt{Morph.Morphic}, the case in which
the iterated outputs are prefixes. No external classification of
morphic words is required.

\paragraph{Verification boundary.}
The proof has no admitted lemmas and uses the standard Lean
axioms of propositional extensionality, classical choice and
quotient soundness. Choice is used in existence arguments, for
example when extracting an infinite word. The constructions and
the finite search have executable definitions. The computability
model, the universality of two-counter machines and the translation
to a statement about $\Pi^0_1$-completeness in a formal theory of
computability are outside the Lean development. The last part of
Section~\ref{conclude} supplies the mathematical argument.

\section*{Use of generative AI}
I posed the questions about Cassaigne's conjecture and the
computability of the avoidability index, and suggested investigating
undecidability by encoding computations. I also asked for a
reduction to triples of distinct variables and for a proof of
the ternary upper bound using the Thue--Morse word. OpenAI's
ChatGPT developed the mathematical constructions and proofs in
the ensuing dialogue and generated the manuscript, the Lean
formalization and the verification scripts. I take responsibility
for the contents of this article.

\end{document}